\documentclass[11pt,a4paper]{article}
\usepackage[T1]{fontenc}
\usepackage[utf8]{inputenc}
\usepackage{lmodern}
\usepackage[margin=27mm]{geometry}
\usepackage{amsmath,amssymb,amsthm,mathtools,amsfonts,,mathrsfs}
\usepackage{enumitem}
\usepackage{needspace}
\usepackage[noadjust]{cite}
\usepackage{bm}
\usepackage{xcolor}
\usepackage{hyperref}
\hypersetup{
  colorlinks=true,
  citecolor=blue,
  linkcolor=blue,
  urlcolor=blue
}

\setlist{itemsep=0.25em,topsep=0.5em}

\makeatletter
\renewenvironment{proof}[1][\proofname]{%
	\par
	\pushQED{\qed}%
	\normalfont
	\topsep6\p@\@plus6\p@\relax
	\trivlist
	\item[\hskip\labelsep\bfseries #1\@addpunct{.}]%
	\ignorespaces
}{%
	\popQED
	\endtrivlist
	\@endpefalse
}
\makeatother

\usepackage{microtype}
\numberwithin{equation}{section}
\theoremstyle{plain}
\newtheorem{theorem}{Theorem}[section]
\newtheorem{lemma}[theorem]{Lemma}
\newtheorem{corollary}[theorem]{Corollary}
\newtheorem{proposition}[theorem]{Proposition}
\theoremstyle{definition}
\newtheorem{example}[theorem]{Example}
\newtheorem{remark}[theorem]{Remark}
\newtheorem{conjecture}[theorem]{Conjecture}
\theoremstyle{plain}

\DeclareMathOperator{\CP}{\mathcal{CP}}
\DeclareMathOperator{\COP}{\mathcal{COP}}
\DeclareMathOperator{\C}{\mathcal{C}}
\DeclareMathOperator{\diag}{diag}
\DeclareMathOperator{\tr}{tr}
\DeclareMathOperator{\rank}{rank}
\DeclareMathOperator{\supp}{supp}
\DeclareMathOperator{\dist}{dist}

\newcommand{\one}{\mathbf{1}}
\newcommand{\R}{\mathbb{R}}
\newcommand{\ip}[2]{\langle #1,#2\rangle}
\newcommand{\Ut}{U_{\triangle}}
\newcommand{\bst}{\beta_*}
\newcommand{\ve}[1]{\bm{#1}}

\title{$A_\alpha$-matrix thresholds, Schrijver number, and the clique number}

\author{
  Xin Liu\textsuperscript{a,b},\quad 
  Xiying Yuan\textsuperscript{a,b,}\thanks{Corresponding author.
  \newline
    Email addresses: lxin53850@gmail.com (X. Liu), xiyingyuan@shu.edu.cn (X. Yuan)}
  \\[0.6em]
  \small\textsuperscript{a}Department of Mathematics,
  Shanghai University, Shanghai 200444, PR China\\[0.25em]
  \small\textsuperscript{b}Newtouch Center for Mathematics of
  Shanghai University, Shanghai 200444, PR China
}

\date{}

\begin{document}

\maketitle
\begin{abstract}
Let $G$ be a graph with at least one edge, and let $A_\alpha(G)=\alpha D(G)+(1-\alpha)A(G)$, where $A(G)$ is the adjacency matrix and $D(G)$ is the diagonal degree matrix.
Denote by $\alpha_0(G)$ and $\alpha_0^{\C}(G)$ the smallest parameters $\alpha\in[0,1]$ for which $A_\alpha(G)$ is positive semidefinite and completely positive, respectively.
For the positive semidefinite threshold, we prove that
$1/\alpha_0(G)\le\vartheta'(\overline G)$. This sharpens the bound of Coutinho and Oliveira, since the Schrijver and Lov\'asz numbers of the complement $\overline G$ satisfy $\vartheta'(\overline G)\le\vartheta(\overline G)$.
For graphs $G$ admitting a chordal completion with the same clique number, 
we characterize the optimal matrices for $\vartheta'(\overline G)$ are exactly the convex combinations of normalized maximum-clique matrices and each optimal edge-weight assignment is a unique nonnegative combination of maximum-clique edge indicators.
The description of these results proves the conjecture of Chung and Richardson for this class of graphs, while an explicit optimal matrix for $K_{2,2,2}$ gives a counterexample in general.

The completely positive threshold $\alpha_0^{\C}(G)$ is equal to the optimal value of the copositive program of Coutinho and Oliveira.
It attains the lower bound $1/\omega(G)$ precisely when $G$ admits a fractional maximum-clique edge decomposition and it attains the upper bound $1/2$ precisely when $G$ has a triangle-free connected component containing an edge.
Fractional triangle packings give a spectral upper bound on $\alpha_0^{\C}(G)$, which is exact within a specified class of completely positive decompositions.
\end{abstract}



\section{Introduction}
Let $G=(V,E)$ be a finite simple undirected graph with $n=|V(G)|$ vertices and $m=|E(G)|>0$ edges. Let $A=A(G)$ be its adjacency matrix, $D=D(G)$ be the diagonal degree matrix, and $L(G)=D(G)-A(G)$ be the Laplacian matrix.
Throughout this paper, let \(\omega(G)\), \(\chi(G)\), and \(i(G)\) denote the clique number, chromatic number, and independence number of $G$, respectively.

Nikiforov~\cite{Nikiforov} introduced the family
\[
 A_{\alpha}(G)=\alpha D(G)+(1-\alpha)A(G),\qquad 0\le \alpha\le1,
\]
to unify the adjacency and signless Laplacian spectral theories. 
Nikiforov and Rojo~\cite{NR} studied the positive semidefiniteness of this family and defined the positive semidefinite threshold
\[
 \alpha_0(G)=\min\{\alpha\in[0,1]:A_{\alpha}(G)\succeq0\}.
\]
Nikiforov and Rojo~\cite[Proposition 6 and Corollary 11]{NR} proved the bounds
\begin{equation}\label{eq:chromatic}
\frac1{\chi(G)}\le\alpha_0(G)\le\frac12.
\end{equation}
Moreover, equality in the upper bound holds if and only if \(G\) has a bipartite connected component containing an edge.

Let $\ve{1}$ and $J$ denote the all-ones column vector and the all-ones matrix of appropriate sizes, respectively. On the space of real symmetric matrices, we use the trace inner product $\ip{X}{Y}=\tr(XY)$. We write $X\ge0$ for entrywise nonnegativity, $X\succ0$ for positive definiteness, and $X\succeq0$ for positive semidefiniteness. Write $\overline G$ for the complement of $G$.

The Lov\'asz number provides a connection between the spectral bounds and Shannon capacity. Let \(\Theta(G)\) denote the Shannon capacity of \(G\).  Lov\'asz~\cite{Lovasz} proved that
\[
  i(G)\le\Theta(G)\le\vartheta(G),
\]
and showed that $\Theta(C_5)=\vartheta(C_5)=\sqrt5$ for the 5-cycle $C_5$.
The Sandwich Theorem~\cite{BH2012,Knuth1994} states that
\begin{equation}\label{eq:capacitybounds}
 \omega(G)\le\vartheta(\overline G)\le\chi(G).
\end{equation}
Lov\'asz~\cite[Theorem 4]{Lovasz} established the semidefinite programming formulation of $\vartheta$ as follows
\[
 \vartheta(G)=\max\{\ip{J}{X}:X\succeq0,\ \tr X=1,
 X_{uv}=0\ (uv\in E(G))\}.
\]
Adding the entrywise nonnegativity constraint gives the Schrijver number~\cite{Schrijver1979Theta}
\[
 \vartheta'(G)=\max\bigl\{\langle J,X\rangle :
 X\succeq0,\ X\ge0,\ \operatorname{tr}X=1, 
 X_{uv}=0\ (uv\in E(G))\bigr\}.
\]
Schrijver~\cite[Theorem 1]{Schrijver1979Theta} proved that
\[
 i(G)\le\vartheta'(G)\le\vartheta(G).
\]

From an optimization perspective, Coutinho and Oliveira~\cite{CO} formulated $\alpha_0(G)$ as a semidefinite program and gave a dual formulation with the same optimal value:
\begin{equation}\label{eq:psddual}
 \begin{aligned}
 \alpha_0(G)&=\min\{\alpha\ge0:A_\alpha(G)\succeq0\}\\
 &=\sup\{\ip{-A(G)}{X}:X\succeq0,\ \ip{L(G)}{X}\le1\}.
 \end{aligned}
\end{equation}
Coutinho and Oliveira~\cite[Theorem 3]{CO} strengthened the chromatic lower bound to
\begin{equation}\label{eq:known}
 \alpha_0(G)\ge\frac1{\vartheta(\overline G)},
 \qquad\text{equivalently}\qquad
 \frac1{\alpha_0(G)}\le\vartheta(\overline G).
\end{equation}

In section~\ref{sec:alpha0-schrijver}, we show that the Schrijver number sharpens \eqref{eq:known} to $1/\alpha_0(G)\le\vartheta'(\overline G)$.
The equality holds precisely when $1/\alpha_0(G)=\vartheta(\overline G)$.
To study the matrices attaining the Schrijver optimum, we express Galtman’s weighted spectral characterization~\cite{Galtman2000Spectral} in terms of $A_\alpha$-thresholds. The direct proof identifies the edge weights associated with an optimal matrix.
Moreover, we present that if $G$ admits a chordal completion with the same clique number, its maximum cliques determine all optimal matrices. Under this hypothesis, each optimal edge-weight assignment also has a unique representation by maximum-clique edge indicators. 
The matrix decomposition implies that the conjecture of Chung and Richardson~\cite[Conjecture~5.7]{ChungRichardson2006} holds for this class of graphs. An explicit optimal matrix for $K_{2,2,2}$ shows that the conjecture fails in general. 
Section~\ref{subsec:capacity} gives examples showing that neither \(1/\alpha_0(G)\) nor \(\vartheta'(\overline G)\) are generally comparable to \(\Theta(\overline G)\).

The bound in~\eqref{eq:known} is not valid when $\vartheta(\overline G)$ is replaced by $\omega(G)$. For example,
\[
\alpha_0(C_5)=\frac{1}{\sqrt5}
<\frac12=\frac{1}{\omega(C_5)}.
\]
Motivated by the Motzkin-Straus formula~\cite{MotzkinStraus} and copositive programming formulations of graph parameters~\cite{dKP}, Coutinho and Oliveira~\cite[(15) and Theorem~9]{CO} considered the copositive analogue of the second optimization problem in~\eqref{eq:psddual}, replacing the positive semidefinite cone by the copositive cone.
The completely positive and copositive cones are
\[
 \CP_n=\left\{\sum_{j=1}^q \ve{b}_j\ve{b}_j^T:q<\infty,\ \ve{b}_j\ge0\right\},
 \qquad
 \COP_n=\{X\in\mathcal{S}^n:\ve{x}^TX\ve{x}\ge0\text{ for all }\ve{x}\ge0\}.
\]
Here, $\mathcal{S}^n$ is the space of real symmetric \(n\times n\) matrices.
Both cones are closed and convex, and are dual to each other~\cite{BSM}. Coutinho and Oliveira~\cite[(15)]{CO} defined
\begin{equation}\label{eq:CPdual}
\alpha_0^{\C}(G)=
\max\{\langle-A(G),X\rangle:
X\in\mathcal{COP}_n,\ \langle L(G),X\rangle\le1\}
\end{equation}
and showed that its optimal value lies between
$1/\omega(G)$ and $1/2$.

In section~\ref{sec:bounds}, we identify the optimal value in~\eqref{eq:CPdual} with the completely positive threshold
\[
\alpha_0^{\C}(G)
=\min\{\alpha\in[0,1]:A_\alpha(G)\in {\CP}_n\}.
\]
Using this formulation, we characterize equality in both bounds of
Coutinho and Oliveira~\cite[Theorem~9]{CO}. The lower bound is attained precisely when \(G\) admits a fractional maximum-clique edge decomposition. The upper bound is attained precisely when \(G\) has a triangle-free connected component containing an edge. 
For connected graphs that contain a triangle, fractional triangle packings then provide explicit upper bounds below $1/2$. Their optimization is formulated as a semidefinite program, and the resulting bound is the smallest feasible parameter
within a specified class of completely positive decompositions.

For completeness, we set $\alpha_0^{\C}(G)=\alpha_0(G)=0$ when \(G\) is edgeless. Unless stated otherwise, the results below concern graphs with at least one edge. Isolated vertices do not affect either threshold. Whenever \(D^{-1/2}\) is used, the isolated vertices are first deleted. 
Let $d_v$ denote the degree of $v$. Let $K_q$ and $\overline K_q$ denote the complete and edgeless graphs of order $q$. The symbols $\cup$, $\vee$, and $\square$ denote disjoint union, join, and Cartesian product, respectively. Let $\ve{e}_v$ and $\one_S$ be the standard basis vector corresponding to \(v\) and characteristic vector of $S$, respectively.

\section{\texorpdfstring{Parameters $\alpha_0(G)$ and Schrijver number}{Parameters alpha0(G) and Schrijver number}}\label{sec:alpha0-schrijver}

Recall the semidefinite formulation of the Schrijver number given in the introduction. The following theorem replaces \(\vartheta(\overline G)\) in~\eqref{eq:known} by \(\vartheta'(\overline G)\) and shows that the two bounds have the same equality cases.

\begin{theorem}
\label{thm:alpha0-schrijver-unweighted}
Let \(G\) have at least one edge. Then
\begin{equation}
\label{eq:alpha0-schrijver-chain}
 \frac{1}{\alpha_0(G)}\le\vartheta'(\overline G)\le\vartheta(\overline G).
\end{equation}
Moreover,
 $\frac{1}{\alpha_0(G)}=\vartheta'(\overline G)
 \quad \text{if and only if} \quad
 \frac{1}{\alpha_0(G)}=\vartheta(\overline G)$.
\end{theorem}

\begin{proof}
Let
\[
 X_0=\frac{A_{\alpha_0(G)}(G)}{2m\alpha_0(G)}.
\]
The matrix \(X_0\) is positive semidefinite and entrywise nonnegative.
\((X_0)_{uv}=0\) for every pair of distinct nonadjacent vertices \(u,v\) of \(G\). Moreover, $\operatorname{tr}A_{\alpha_0(G)}(G)=2m\alpha_0(G)$, $A_{\alpha_0(G)}(G)\mathbf{1}=D(G)\mathbf{1}$.
Thus, \(\operatorname{tr}X_0=1\) and
\(\langle J,X_0\rangle=1/\alpha_0(G)\).
This proves~\eqref{eq:alpha0-schrijver-chain}.

Suppose that \(1/\alpha_0(G)=\vartheta'(\overline G)\).
If \(\vartheta(\overline G)>1/\alpha_0(G)\), there is a feasible matrix
\(Y\) for the Lov\'asz program with
\(\langle J,Y\rangle>\langle J,X_0\rangle\).
Both matrices have nonnegative diagonal entries and zero at off-diagonal positions corresponding to nonedges of \(G\).
Since $0<\alpha_0(G)\le1/2$, every entry of $X_0$ corresponding to an edge of $G$ is strictly positive. There are only finitely many such entries, so
$X_\varepsilon=(1-\varepsilon)X_0+\varepsilon Y$ remains entrywise nonnegative for all sufficiently small $\varepsilon>0$.
It is also positive semidefinite, has trace one, and satisfies the required zero constraints. 
Therefore, $X_\varepsilon$ is feasible for \(\vartheta'(\overline G)\) for all sufficiently small $0<\varepsilon<1$.
Since \(\langle J,Y\rangle>\langle J,X_0\rangle\), we have
\[
\langle J,X_\varepsilon\rangle
=(1-\varepsilon)\langle J,X_0\rangle
+\varepsilon\langle J,Y\rangle
=\langle J,X_0\rangle+\varepsilon(\langle J,Y\rangle-\langle J,X_0\rangle)>\langle J,X_0\rangle
=\frac1{\alpha_0(G)},
\]
contradicting the optimality of \(X_0\).

The reverse implication follows from~\eqref{eq:alpha0-schrijver-chain}.
\end{proof}

Let \(G\) be a graph with at least one edge. Assign a nonnegative weight \(w_{uv}\) to each edge \(uv\in E(G)\), with at least one edge receiving a positive weight. Write \(w\) for this assignment and \(G_w\) for the resulting weighted graph. The weighted adjacency matrix \(A(G,w)\) has entry \(w_{uv}\) if \(uv\in E(G)\) and \(0\) otherwise. The weighted degree of a vertex \(v\) is
\[
d_w(v)=\sum_{u:\,uv\in E(G)} w_{uv},
\]
and the weighted degree matrix is \(D(G,w)=\operatorname{diag}(d_w(v):v\in V(G))\). Define
\[
A_\alpha(G,w)=\alpha D(G,w)+(1-\alpha)A(G,w)
\]
and
\[
\alpha_0(G,w)=\min\{\alpha\in[0,1]:A_\alpha(G,w)\succeq0\}.
\]
Edges of weight zero and vertices of weighted degree zero are allowed.
The identities
\begin{align*}
D(G,w)-A(G,w)
 &=\sum_{uv\in E(G)}w_{uv}(\ve{e}_u-\ve{e}_v)(\ve{e}_u-\ve{e}_v)^T,\\
 D(G,w)+A(G,w)
 &=\sum_{uv\in E(G)}w_{uv}(\ve{e}_u+\ve{e}_v)(\ve{e}_u+\ve{e}_v)^T
\end{align*}
show that the feasible parameters form the interval
\([\alpha_0(G,w),1]\) and that \(\alpha_0(G,w)\le 1/2\).
Since \(A(G,w)\) is nonzero and has trace zero, \(\alpha_0(G,w)>0\).

Galtman in~\cite[Theorem~1]{Galtman2000Spectral} showed that the Delsarte number $\vartheta'(\overline G)$ may be formulated in terms of the largest eigenvalue of a weighted normalized Laplacian.
The following theorem gives the corresponding formulation in terms of the weighted threshold \(\alpha_0(G,w)\). Its proof relates the optimal matrices to the optimal edge weights.

\begin{theorem}
\label{thm:alpha0-schrijver-weighted}
Let \(G\) be a graph with at least one edge. Then
\begin{equation}
\label{eq:alpha0-schrijver-weighted}
 \min_{w\ge0,\ w\ne0}\alpha_0(G,w)
 =\frac{1}{\vartheta'(\overline G)}.
\end{equation}
\end{theorem}

\begin{proof}
Write \(\sigma=\vartheta'(\overline G)\).
For a nonzero weight \(w\ge0\), set \(W=\sum_{uv\in E(G)}w_{uv}\) and \(\widetilde\alpha=\alpha_0(G,w)\).
The matrix $A_{\widetilde{\alpha}}(G,w)/{(2W \widetilde\alpha)}$ is feasible for the Schrijver program for \(\overline G\).
Indeed, its trace is one because  \(\operatorname{tr}A_{\widetilde{\alpha}}(G,w)=2W \widetilde\alpha\).
Its objective value is $1/\widetilde{\alpha}$ because $\langle J,A_{\widetilde{\alpha}}(G,w)\rangle=2W$. Thus \(\widetilde\alpha\ge 1/\sigma\).

The feasible set of the Schrijver program for \(\overline G\) is nonempty, since it contains \(I/n\), and is a closed subset of the compact set of positive semidefinite matrices with trace one. Hence, there exists an optimal matrix \(X\), with \(\langle J,X\rangle=\sigma\).
For any vector \(\ve{y}>0\), let \(Y\) be the diagonal matrix with
\(Y_{vv}=\ve{y}_v\). The matrix
\[
 \frac{YXY}{\operatorname{tr}(YXY)}
\]
is feasible. Positive diagonal congruence preserves zero constraints,
entrywise nonnegativity and positive semidefiniteness.
Since \(\ve{y}>0\), \(X\succeq0\), and \(\operatorname{tr}X=1\), we have \(\operatorname{tr}(YXY)=\sum_v y_v^2X_{vv}>0\).
Its objective value is
\[
 f(\ve{y})=\frac{\ve{y}^T X \ve{y}}{\sum_{v\in V(G)}X_{vv} \ve{y}_v^2}.
\]
At $\ve{y}=\ve{1}$, we have $f(\ve{1})=\frac{\ve{1}^TX\mathbf1}{\operatorname{tr}X}=\sigma$.
This differentiable function on the positive orthant attains its maximum
\(\sigma\) at \(\ve{y}=\ve{1}\). 
Differentiating at \(\ve{y}=\ve{1}\), and using \(\operatorname{tr}X=1\) and \(\langle J,X\rangle=\sigma\), gives
\[
0=
\left.\frac{\partial f}{\partial y_v}\right|_{\ve{y}=\ve{1}}
=
2(X\ve{1})_v-2\sigma X_{vv}
\qquad(v\in V(G)).
\]
Thus \((X\bm{1})_v= \sigma X_{vv}\).

Assign weight \(w_{uv}=X_{uv}\) to each edge \(uv\) of \(G\).
These weights are nonnegative and at least one is positive, since
\(\sigma\ge i(\overline G)\ge2\) and
\(\langle J,X\rangle=1+2\sum_{uv\in E(G)}X_{uv}\).
For this weight vector,
\[
 (D(G,w))_{vv}=(\sigma-1)X_{vv},
 \qquad
 A_{1/\sigma}(G,w)=\left(1-\frac1{\sigma}\right)X\succeq0.
\]
Hence \(\alpha_0(G,w)\le 1/\sigma\), which proves attainment and equality.
\end{proof}

\subsection{Characterization of optimal matrices and edge weights}\label{sec:ow-main}
Following Chung and Richardson~\cite{ChungRichardson2006}, who studied
the supports of optimal weights and optimal matrices, we write
$\sigma(G)=\vartheta'(\overline G)$.
A nonzero nonnegative edge-weight assignment $\widetilde w$ is called optimal if $\alpha_0(G,\widetilde w)=\frac{1}{\sigma(G)}$.
Let $\omega=\omega(G)$, and let $\mathcal K_\omega(G)$ denote the set of cliques of order $\omega$ in $G$. For \(C\in\mathcal K_\omega(G)\), write
$X_C=\frac1\omega\mathbf1_C\mathbf1_C^{\mathsf T}$.

A graph is chordal if it has no induced cycle of length at least four. 
A chordal completion~\cite{ChungMumford1994}, also called a triangulation~\cite{Mohring1996}, of $G=(V(G),E(G))$ is a chordal graph $F=(V(G),E(F))$ such that $E(G)\subseteq E(F)$. 
A graph $G$ is perfect if $\chi(H)=\omega(H)$ for every induced subgraph $H$ of $G$.

\begin{lemma}[\cite{Berge1960}]
\label{lem:chordal-perfect}
Chordal graphs are perfect.
\end{lemma}

An ordering $v_1,\ldots,v_n$ of $V(G)$ is a perfect elimination ordering if, for every $i$, the vertices in
\[
  N_G^+(v_i)=\{v_j:j>i,\ v_iv_j\in E(G)\}
\]
are pairwise adjacent. 

\begin{lemma}[\cite{RoseTarjanLueker1976}]
\label{lem:chordal-peo}
Every chordal graph admits a perfect elimination ordering.
\end{lemma}

For a graph $G$, let $\mathcal M^+(G)$ denote the closed cone of real positive semidefinite matrices $M=(m_{uv})_{u,v\in V(G)}$ such that $m_{uv}=0$ whenever $u\ne v$ and $uv\notin E(G)$.
For $V' \subseteq V(G)$, write $G[V']$ for the subgraph of $G$ induced by $V'$. We regard a matrix in $\mathcal M^+(G[V'])$ as a matrix indexed by $V(G)$ by extending it by zero outside $V' \times V'$.

\begin{lemma}[\cite{Agler1988}]
\label{lemma:chordal graph}
Let $T_1,\ldots,T_p$ be the maximal cliques of a graph $F$. Then $F$ is a chordal graph if and only if every $M\in \mathcal M^+(F)$ admits a decomposition
\[
   M=M_1+\cdots+M_p,
   \qquad M_j\in \mathcal M^+(F[T_j])\quad (1\le j\le p).
\]
\end{lemma}

\begin{theorem}\label{thm:chordal-optimal-weights}
Suppose that $G$ has at least one edge and admits a chordal completion $F$ satisfying $\omega(F)=\omega(G)=\omega$. Then the following statements hold.
\begin{enumerate}[label=\textup{(\roman*)}]
\item
A matrix $X$ is optimal for $\sigma(G)$ if and only if it admits a representation of the form
\[
X=\sum_{C\in\mathcal K_\omega(G)}
\lambda_C\frac{\mathbf1_C\mathbf1_C^T}{\omega},
\qquad
\lambda_C\ge0,
\qquad
\sum_{C\in\mathcal K_\omega(G)}\lambda_C=1.
\]
\item
A nonzero nonnegative edge-weight assignment $\widetilde w$ is optimal if and only if there exist nonnegative coefficients $a_C$, indexed by $C\in\mathcal K_\omega(G)$, such that
\begin{equation}\label{eq:optimal-clique-weights}
\widetilde w_e=
\sum_{\substack{C\in\mathcal K_\omega(G)\\ e\subseteq C}}a_C
\qquad (e\in E(G)).
\end{equation}
For each optimal assignment $\widetilde w$, these coefficients
are uniquely determined.
If every $\widetilde w_e$ is an integer, then every $a_C$
is an integer.

\end{enumerate}
\end{theorem}

\begin{proof}
Since $F$ is chordal, Lemma~\ref{lem:chordal-perfect} gives $\chi(F)=\omega(F)=\omega$.
Since $G$ is a spanning subgraph of $F$, we obtain
$\omega \leq \sigma(G)\leq \chi(G) \leq \chi(F) =\omega.$
Hence $ \sigma(G) =\omega.$

(i) Let $X$ be optimal for the Schrijver program for $\overline G$.
Since $X$ is feasible for $\sigma(G)$, we have $X\in\mathcal M^+(G)$. As $E(G)\subseteq E(F)$, every nonedge of $F$ is also a nonedge of $G$, and hence $X\in\mathcal M^+(F)$.
By Lemma~\ref{lemma:chordal graph}, $X$ is a sum of positive semidefinite matrices supported on the maximal cliques of $F$. Applying the spectral decomposition to each clique block and extending the resulting vectors by zero, we obtain $X=\sum_\ell \ve{b}_\ell \ve{b}_\ell^{\mathsf T}$, where every nonzero $\ve{b}_\ell$ is supported on a maximal clique of $F$.
Since $\langle J,X\rangle=\omega$ and $\operatorname{tr}X=1$,
\[
\omega
=\sum_\ell(\ve{1}^{\mathsf T} \ve{b}_\ell)^2
\le
\sum_\ell
|\operatorname{supp}(\ve{b}_\ell)|\,\|\ve{b}_\ell\|^2
\le
\omega\sum_\ell\|\ve{b}_\ell\|^2
=\omega.
\]
Equality therefore holds in each term of both inequalities. Consequently, 
every nonzero $\ve{b}_\ell$ has support of size $\omega$ and is constant on its support.
Hence
\[
X=\sum_Q\gamma_Q\ve{1}_Q\ve{1}_Q^{\mathsf T},
\qquad \gamma_Q\ge0,
\]
where the sum is over cliques of order $\omega$ in $F$.
If $\gamma_Q>0$ and $Q$ contains a nonedge $uv$ of $G$, then $X_{uv}\ge\gamma_Q>0$, contradicting feasibility $X_{uv}=0$. Therefore every clique with positive coefficient belongs to $\mathcal K_\omega(G)$.
Write \[
X=\sum_{C\in\mathcal K_\omega(G)}
\gamma_C\ve{1}_C\ve{1}_C^T,
\qquad \gamma_C\ge0.
\] 
Since $\operatorname{tr}X=1$ and $\operatorname{tr}(\ve{1}_C\ve{1}_C^T)=|C|=\omega$, we have $\sum_C\omega\gamma_C=1$.
Setting $\lambda_C=\omega\gamma_C$, we obtain $\lambda_C\ge0$, $\sum_C\lambda_C=1$.
This proves that every optimal matrix is a convex combination of the matrices
$\ve{1}_C\ve{1}_C^{\mathsf T}/\omega$, where $C$ ranges over the maximum cliques of $G$. 
Conversely, every such convex combination is feasible and attains the optimal value $\omega$, since each of these matrices is feasible and has objective value $\omega$.

(ii) Let $W=\sum_{e\in E(G)} \widetilde w_e>0$. If $\widetilde w$ is optimal, the construction in the proof of Theorem~\ref{thm:alpha0-schrijver-weighted} gives the optimal matrix
\[
  X_{\widetilde w}=\frac{\omega}{2W}A_{1/\omega}(G,\widetilde w).
\]

Write $X_{\widetilde w}=\sum_C\lambda_C X_C$, where $\lambda_C\ge0$ and
$\sum_C\lambda_C=1$. Comparing the entry indexed by an edge $uv$
gives
\[
  \frac{\omega-1}{2W} \widetilde w_{uv}
   =\frac{1}{\omega}\sum_{\substack{C\in\mathcal K_\omega(G)\\ \{u,v\}\subseteq C}}\lambda_C.
\]
Taking $a_C=2W\lambda_C/[\omega(\omega-1)]$ proves the necessity of~\eqref{eq:optimal-clique-weights}.

Conversely, each clique $C$ containing $v$ contributes $a_C$ to exactly $\omega-1$ edges incident with $v$.
Hence
\[
  d_{\widetilde w}(v)
  =\sum_{u:uv\in E(G)}\widetilde w_{uv}
  =\sum_{u:uv\in E(G)}\sum_{\{u,v\}\subseteq C}a_C
  =(\omega-1)\sum_{\substack{C\in\mathcal K_\omega(G)\\ v \in C}}a_C.
\]
Comparing diagonal and off-diagonal entries gives
\[
  A_{1/\omega}(G,\widetilde w)
  =\frac{\omega-1}{\omega}\sum_{C\in\mathcal K_\omega(G)}
       a_C\one_C\one_C^{\mathsf T}\succeq0.
\]
It follows that $\alpha_0(G,\widetilde w)\le1/\omega$. By Theorem~\ref{thm:alpha0-schrijver-weighted}, the minimum over all nonzero nonnegative assignments is
$1/\vartheta'(\overline G)=1/\omega$, so $\widetilde w$ is optimal.

It remains to prove uniqueness. Fix a perfect elimination ordering of $F$. For $C\in\mathcal K_\omega(G)$, let $v_i$ be its first vertex in this ordering. Then
$C\setminus\{v_i\}\subseteq N_F^+(v_i)$. Since $\{v_i\}\cup N_F^+(v_i)$ is a clique of $F$ and $|C|=\omega(F)$,
we have
\[
  C=\{v_i\}\cup N_F^+(v_i).
\]
In particular, distinct maximum cliques of $G$ have distinct first vertices. List these cliques as $C_1,\ldots,C_h$ in increasing order of their first vertices. For each $j$, choose an edge $e_j$ of $C_j$ incident with its first vertex. If another maximum clique contains $e_j$, it contains that vertex as well. Its first vertex must occur strictly earlier, since it cannot have the same first vertex as $C_j$. Thus the equation for $e_j$ in \eqref{eq:optimal-clique-weights} gives
\[
  a_{C_j}=\widetilde w_{e_j}-
      \sum_{\substack{i<j\\e_j\subseteq C_i}}a_{C_i}.
\]
Starting with $j=1$, this recursion determines every coefficient. If the edge weights are integers, induction on $j$ shows that all the coefficients are integers.
\end{proof}

\begin{corollary}\label{cor:ow-uniform}
Under the hypotheses of Theorem~\ref{thm:chordal-optimal-weights}, an edge has
weight zero in every optimal assignment if and only if it belongs to no
maximum clique. There is an optimal assignment positive on every edge if
and only if every edge belongs to a maximum clique. Moreover,
$\alpha_0(G)=1/\omega$ if and only if $E(G)$ can be partitioned into the edge sets of cliques of order $\omega$. Such a partition, when it
exists, is unique.
\end{corollary}
\begin{proof}
An edge outside all maximum cliques has weight zero by \eqref{eq:optimal-clique-weights}. 
Taking \(a_C=1\) for every maximum clique and defining \(\widetilde w\) by \eqref{eq:optimal-clique-weights} gives an optimal assignment positive on every edge belonging to a maximum clique.

For the uniform assignment $\widetilde w_e=1$, we have \(\alpha_0(G,\widetilde w)=\alpha_0(G)\). Since \(\sigma(G)=\omega\), this assignment is optimal if and only if \(\alpha_0(G)=1/\omega\).
The required coefficients satisfy
\[
\sum_{\substack{C\in\mathcal K_\omega(G)\\ e\in E(C)}}a_C=1
\qquad\text{for every }e\in E(G).
\]
Under the chordal completion hypothesis, Theorem~\ref{thm:chordal-optimal-weights} implies that, if a nonnegative solution exists, it is unique and all its
coefficients are integers.
For each maximum clique $C$, choosing any edge of $C$ in the equation above gives $0\le a_C\le1$. Thus, every coefficient is either zero or one.
The same equations show that each edge belongs to exactly one clique with coefficient one, so these cliques form a $K_\omega$-decomposition of $G$.
Conversely, a $K_\omega$-decomposition gives a solution by assigning coefficient one to its cliques and zero to all other maximum cliques.
Since the solution is unique, the decomposition is also unique.
\end{proof}

\subsection{A counterexample to a conjecture of Chung and Richardson}
\label{sec:ow-counter}
Theorem~\ref{thm:chordal-optimal-weights} describes the optimal matrices when \(G\) admits a chordal completion with the same clique number. Chung and Richardson~\cite{ChungRichardson2006} asked whether every optimal matrix is a convex combination of optimal matrices whose edge support graphs are $\sigma(G)$-critical.

A feasible matrix $X$ in the Schrijver program for $\overline G$
is optimal if $\langle J,X\rangle=\sigma(G)$.
For such a feasible matrix, its edge support graph $H_X$ is the spanning subgraph of $G$ defined by
\[
V(H_X)=V(G),\qquad
E(H_X)=\{uv\in E(G):X_{uv}>0\}.
\]
Since $X$ is entrywise nonnegative, this edge set consists precisely of the pairs corresponding to its nonzero off-diagonal entries.

Let $H$ be a graph, and $k=\sigma(H)$. Chung and Richardson ~\cite[Definition~5.2]{ChungRichardson2006} call $H$ $k$-$\sigma$ -critical if
$\sigma(H)=k$ and $\sigma(H-e)<k$ for every $e\in E(H)$. Here $H-e$ is obtained by deleting $e$ and retaining all vertices. 
A subgraph $H\subseteq G$ is a $\sigma(G)$-critical subgraph of $G$ if
\[
\sigma(H)=\sigma(G)
\quad\text{and}\quad
\sigma(H-e)<\sigma(G)
\qquad\text{for every }e\in E(H).
\]
Thus, $H$ retains the $\sigma$-value of $G$, but removing any edge
of $H$ decreases this value. The subgraph $H$ is not required to be induced.

\begin{conjecture}[{Chung and Richardson~\cite[Conjecture~5.7]{ChungRichardson2006}}]\label{conjecture:chung}
Let $G$ be a graph. For each optimal matrix $B$ in the trace-one
Schrijver program for $\vartheta'(\overline G)$, there exist optimal
matrices $B_1,\ldots,B_k$ for the same program and nonnegative
coefficients $\lambda_1,\ldots,\lambda_k$ such that
\[
  B=\sum_{i=1}^{k}\lambda_i B_i,
  \qquad \sum_{i=1}^{k}\lambda_i=1,
\]
and the edge support graph $H_{B_i}$ is a $\sigma(G)$-critical subgraph of $G$ for every $i$.
\end{conjecture}

The conclusion of Conjecture~\ref{conjecture:chung} does not hold for general
graphs, even when
$\vartheta'(\overline G)=\vartheta(\overline G)=\omega(G)$,
as the following explicit matrix shows.

\begin{theorem}\label{thm:ow-counter}
Let $G=K_{2,2,2}$ with parts $\{1^+,1^-\}$, $\{2^+,2^-\}$, and $\{3^+,3^-\}$.
In the vertex order $1^+,1^-,2^+,2^-,3^+,3^-$, let
\[
X=\frac1{24}
\begin{pmatrix}
4&0&1&3&1&3\\
0&4&3&1&3&1\\
1&3&4&0&1&3\\
3&1&0&4&3&1\\
1&3&1&3&4&0\\
3&1&3&1&0&4
\end{pmatrix}.
\]
Then the following statements hold.
\begin{enumerate}[label=\textup{(\roman*)}]
\item 
$X$ is optimal for the Schrijver program for $\overline G$.
\item
$X$ cannot be expressed as a convex combination of optimal matrices whose edge support graphs are $\sigma(G)$-critical subgraphs of $G$.
\end{enumerate}
\end{theorem}

\begin{proof}
Since $G$ contains a triangle and is $3$-colorable, $3=\omega(G)
\le \sigma(G)\le \vartheta(\overline G)\le \chi(G)=3$.
Hence $\sigma(G)=\vartheta(\overline G)=3$.

(i) We first verify that the displayed matrix $X$ is optimal.
Label the vertices in the three parts $1^+,1^-$, $2^+,2^-$ and $3^+,3^-$.
A direct calculation gives
\[
\operatorname{Spec}(X)
=\left\{\frac12,\frac14,\frac14,0,0,0\right\}.
\]
Hence $X\succeq0$. Moreover, $X$ is entrywise nonnegative, has trace one, and has zero entries at off-diagonal positions corresponding to nonedges of $G$.
Thus $X$ is feasible for the Schrijver program for $\overline G$.
Since each row sums to $1/2$, we have $\langle J,X\rangle=3=\sigma(G)$, so $X$ is optimal.

(ii) We claim that all triangle-free subgraphs $H$ of $G$ satisfy $\sigma(H)<3$.
If $H$ is bipartite, then $\sigma(H)\le\chi(H)\le2$.
Suppose that $H$ is not bipartite. Since $H$ is triangle-free and has at most six vertices, the shortest odd cycle in $H$ has length five. 
This cycle is induced, since a chord would yield a shorter odd cycle.
Write it as $v_0v_1v_2v_3v_4v_0$. There is at most one vertex $x$ outside the cycle. If such a vertex exists, its neighbors on the cycle form
an independent set, since $H$ is triangle-free. It therefore has at most two neighbors on the cycle. Any two nonadjacent vertices of $C_5$ have a common
neighbor on the cycle. Thus, after relabeling the cycle if necessary, we may assume that $N_H(x)\subseteq\{v_1,v_4\}$.

Let $c=\cos(\pi/5)$ and assign to the cycle vertices the unit vectors
\[
p_{v_j} =\left(\cos\frac{4\pi j}{5},\sin\frac{4\pi j}{5} \right),
\qquad j=0,\ldots,4.
\]
The vectors assigned to adjacent cycle vertices have inner product $-c$.
If $x$ exists, set $p_x=p_{v_0}$. Because $v_0$ is adjacent to both $v_1$ and $v_4$, the same inner product identity holds on every edge incident with $x$.
Consequently, the Gram matrix
\[
M=(\langle p_u,p_v\rangle)_{u,v\in V(H)}
\]
is positive semidefinite, has diagonal entries equal to one, and satisfies $M_{uv}=-c$ for every $uv\in E(H)$.

Let $Y$ be any feasible matrix for the Schrijver program for $\overline H$.
Its off-diagonal entries are zero on nonedges of $H$, and $\operatorname{tr}Y=1$.
Since $M$ and $Y$ are positive semidefinite,
\[
\begin{aligned}
0\le\langle M,Y\rangle=\sum_{v\in V(H)}Y_{vv}-2c\sum_{uv\in E(H)}Y_{uv}=1-c\bigl(\langle J,Y\rangle-1\bigr).
\end{aligned}
\]
It follows that $\sigma(H)\le 1+\frac1c=\sqrt5<3$, which proves the claim.

Every subgraph $H\subseteq G$ with $\sigma(H)=3$ therefore contains a triangle $T$. If $H$ has an edge $e\notin E(T)$, then $T\subseteq H-e\subseteq G$.
Since $H\subseteq G$, every matrix feasible for $\vartheta'(\overline H)$ extends by zero to a matrix feasible for $\vartheta'(\overline G)$.
Hence $\sigma(H)\le\sigma(G)$.
By monotonicity of $\sigma$, $3=\sigma(T)\le\sigma(H-e)\le\sigma(G)=3$.
Thus $H$ is not $3$-$\sigma$-critical. 
Conversely, $\sigma(K_3)=3$, whereas deleting any edge of $K_3$ gives a path on three vertices, whose $\sigma$-value is $2$. Thus a triangle is $3$-$\sigma$-critical. It follows that the eight triangles of $G$ are precisely its $3$-$\sigma$-critical subgraphs, up to isolated vertices.

Fix one of these triangles $T$, and let $Y$ be an optimal matrix whose edge support graph consists of $T$ and isolated vertices. All off-diagonal entries outside the principal block $Y[T,T]$ are zero.
Set $q=\sum_{v\notin T}Y_{vv}$. Then $q\ge0$ and $\operatorname{tr}Y[T,T]=1-q$. Since $3I_3-J_3 \succeq0 $ and $Y[T,T]\succeq0$,
\[
3=\langle J,Y\rangle
=\langle J_3,Y[T,T]\rangle+q
\le3(1-q)+q
=3-2q.
\]
Hence $q=0$.
Write $S=Y[T,T]$. Since \(3I_3-J_3\succeq0\) and \(S\succeq0\),
the trace equality gives
\[
0=\operatorname{tr}\bigl((3I_3-J_3)S\bigr)
 =\bigl\|(3I_3-J_3)^{1/2}S^{1/2}\bigr\|_F^2.
\]
Hence $(3I_3-J_3)S= \mathbf{0}$, so the range of $S$ is contained in $\ker(3I_3-J_3)=\operatorname{span}\{\mathbf1\}$.
As $S$ is symmetric and has trace one, this gives $S=\frac{1}{3}J_3$. The diagonal entries outside $T$ are nonnegative and sum to zero, so they are also zero.
Thus the unique optimal matrix with this edge support is $X_T=\frac13\mathbf1_T\mathbf1_T^{\mathsf T}$.

Let $F(Y)$ be the sum of $Y_{uv}$ over the unordered edges whose endpoints have opposite signs. A triangle has either zero or two such edges, so $F(X_T)\leq2/3$ for each triangle $T$. 
For every convex combination of these matrices $Y=\sum_T \lambda_TX_T$,
\[
F(Y)=\sum_T\lambda_TF(X_T) \le\sum_T\lambda_T\frac23 =\frac23.
\]
There are six opposite-sign edges in $G$, each with $X_{uv}=3/24$. Hence
\[
 F(X)=6\cdot\frac3{24}=\frac34>\frac23.
\]
Therefore, $X$ is not a convex combination of the matrices $X_T$. 
\end{proof}

\begin{remark}
Under the hypotheses of Theorem~\ref{thm:chordal-optimal-weights}, the Chung–Richardson conjecture holds.
Indeed, writing $\omega=\omega(G)=\sigma(G)$, the theorem expresses every optimal matrix as a convex combination of the matrices $X_C=\frac{1}{\omega}\ve{1}_C\ve{1}_C^{\mathsf T}$, where $C$ ranges over the maximum cliques of $G$. 
Each $X_C$ is optimal, and its edge support graph is a copy of $K_\omega$, together with isolated vertices.
For every edge $e$ of $K_\omega$, the graph $K_\omega-e$ contains $K_{\omega-1}$ and is $(\omega-1)$-colorable. Consequently, $\omega-1\le \sigma(K_\omega-e)\le \chi(K_\omega-e)=\omega-1$.
Since $\sigma(K_\omega)=\omega=\sigma(G)$, the edge support graph of each $X_C$ is $\sigma(G)$-critical.
Thus the convex combination supplied by Theorem~\ref{thm:chordal-optimal-weights} has precisely the form required in Conjecture~\ref{conjecture:chung}.
\end{remark}

\subsection{Comparisons with Shannon capacity}
\label{subsec:capacity}

The bounds $\frac1{\alpha_0(G)} \le\vartheta'(\overline G)\le\vartheta(\overline G)$ and $\Theta(\overline G)\le\vartheta(\overline G)$ do not determine the position of $\Theta(\overline G)$ relative to either of the first two quantities.

For a graph $H$, the strong power $H^{\boxtimes k}$ has vertex set $V(H)^k$. Two distinct vertices $(x_1,\ldots,x_k)$ and $(y_1,\ldots,y_k)$ are adjacent if and only if, for every $i$, either $x_i=y_i$ or $x_iy_i\in E(H)$.
The Shannon capacity ~\cite{Shannon} is
\[
\Theta(H)=\sup_{k\ge1}i(H^{\boxtimes k})^{1/k}
         =\lim_{k\to\infty}i(H^{\boxtimes k})^{1/k}.
\]
A real fitting matrix for a graph $H$ is a real square matrix $F$ indexed by \(V(H)\), with $F_{vv}\ne0$ and $F_{uv}=F_{vu}=0$ whenever $u$ and $v$ are distinct and nonadjacent. 
The Haemers rank bound~\cite{Haemers} states that $\Theta(H)\le\rank_{\R}F $.

To compute \(\alpha_0(G)\), delete the isolated vertices and let $B(G)=D(G)^{-1/2}A(G)D(G)^{-1/2}$. If $\mu=\lambda_{\min}(B(G))$, then \(\alpha_0(G)=-\mu/(1-\mu)\)~\cite{Kepler}.
Indeed, $D(G)^{-1/2}A_\alpha(G)D(G)^{-1/2}=\alpha I+(1-\alpha)B(G)$, which is positive semidefinite exactly when $\alpha+(1-\alpha)\mu\ge0$. In particular, if $G$ is $r$-regular with least adjacency eigenvalue $\tau<0$, then $\frac1{\alpha_0(G)}=1-\frac r\tau$.

\begin{example}\label{ex:schrijver-schlafli}
Let $S$ be the Schläfli graph. It is $16$-regular on $27$ vertices, has clique number $6$, and has adjacency spectrum $\{16^{(1)},4^{(6)},(-2)^{(20)}\}$.
Thus $\alpha_0(S)=1/9$.
The matrix $F_S=2I+A(S)-J=I-A(\overline S)$ has nonzero diagonal entries and zero entries at off-diagonal positions corresponding to nonedges of $\overline S$.
It is a real fitting matrix for $\overline S$ and its spectrum is $\{(-9)^{(1)},6^{(6)},0^{(20)}\}$. Thus $\rank F_S=7 $.
The Haemers rank bound gives $\Theta(\overline S)\le7$.

To prove the matching upper bound \(\vartheta(\overline S)\leq9\), let $Z=\frac95\left(4I-A(S)+\frac49J\right)$.
The adjacency spectrum of $S$ gives $\operatorname{Spec}(Z)
=\{0^{(7)},(54/5)^{(20)}\}$, so $Z\succeq0$.
Moreover, $Z$ has diagonal entries $8$ and satisfies $Z_{uv}=-1$ for every $uv\in E(S)$. Consequently, every feasible matrix $Y$ for $\vartheta(\overline S)$ satisfies $0\le\langle Z,Y\rangle=9-\langle J,Y\rangle$.
Combining this with Theorem~\ref{thm:alpha0-schrijver-unweighted} and $\Theta(\overline S)\ge\omega(S)$ yields
\[
6\le\Theta(\overline S)\le7
<9=\frac1{\alpha_0(S)}
=\vartheta'(\overline S)
=\vartheta(\overline S).
\]

Let $G=S\vee K_1$. The original vertices have degree $17$, and the new vertex has degree $27$. The normalized adjacency matrix $B$ has spectrum $ \{(4/17)^{(6)}, (-2/17)^{(20)}, 1^{(1)},(-1/17)^{(1)}\}$. We obtain $\alpha_0(G)=\frac{2/17}{1+2/17}=\frac2{19} $.
The complement is $\overline S\cup K_1$. Take the fitting matrix
$ F_G=\operatorname{diag}(F_S,1)$, which has rank $8$.
Combining the Haemers bound $\Theta(\overline G)\le8$ with $\omega(G)=7$, we obtain $7\le\Theta(\overline G)\le8<\frac{19}{2}=\frac1{\alpha_0(G)}$.

\end{example}

\begin{example}
Let $G=K_3\square K_2$. This graph is $3$-regular, with adjacency spectrum
$\{3,1,0,0,-2,-2\}$, and $\omega(G)=\chi(G)=3$. Hence $\alpha_0(G)=2/5$.
The inequalities $\omega(G)\le\Theta(\overline G) \le\vartheta(\overline G)\le\chi(G) $ give $\Theta(\overline G)=3$, and therefore
\[
\frac1{\alpha_0(G)}=\frac52<3=\Theta(\overline G).
\]

The same strict inequality occurs for a nonregular graph. Let $G$ be obtained from a triangle by attaching one pendant vertex. Its normalized adjacency matrix has least eigenvalue $\mu=\frac{-3-\sqrt{33}}{12}$, so $\alpha_0(G)=\frac{1+\sqrt{33}}{16}$.
Since $\omega(G)=\chi(G)=3$, the same capacity bounds give
\[
\frac1{\alpha_0(G)}
=\frac{\sqrt{33}-1}{2}
<3=\Theta(\overline G).
\]
\end{example}

\begin{example}
Let $H$ be the graph on $\{0,1\}^5$ in which two distinct vertices are adjacent if and only if their Hamming distance is one or two. Sason ~\cite[Example~5.24]{Sason2024Theta} gives $\vartheta'(H)=4$, $\vartheta(H)=\frac{16}{3}$,
and an independent set of size $20$ in $H^{\boxtimes2}$.
Thus $\Theta(H)\ge\sqrt{20}>\vartheta'(H)$.
Let $G=\overline H$. Then $G$ is $16$-regular, with adjacency spectrum
$\{16^{(1)},(-6)^{(6)},0^{(15)},2^{(10)}\}$.
Consequently,
\[
\frac1{\alpha_0(G)}
=\frac{11}{3}
<\vartheta'(\overline G)
=4
<\sqrt{20}
\le\Theta(\overline G).
\]
\end{example}

These examples show that neither $1/\alpha_0(G)$ nor $\vartheta'(\overline G)$ is comparable in general with the Shannon capacity $\Theta(\overline G)$.

\section{\texorpdfstring{Parameters $\alpha_0^{\C}(G)$ and the clique number}{The parameters alpha0c(G): clique decompositions and triangle packings}}\label{sec:bounds}

Under the chordal completion hypothesis, Corollary~\ref{cor:ow-uniform} characterizes \(\alpha_0(G)=1/\omega(G)\) by an edge partition into maximum cliques.
For the completely positive threshold, the corresponding fractional decomposition characterizes equality in the lower bound
\(\alpha_0^{\C}(G)\geq 1/\omega(G)\) for every graph \(G\)
with at least one edge.

\subsection{A completely positive formulation and equality cases}
\label{subsec:cp-equality}

Let $\omega=\omega(G)$, and let $\mathcal K_\omega(G)$ denote the set of cliques of order $\omega$ in $G$. We say that $G$ admits a fractional maximum-clique edge decomposition, or a fractional $K_\omega$-decomposition, if there are weights $w_C\ge0$, indexed by $C\in\mathcal {K}_\omega(G)$, such that
\begin{equation}\label{eq:fracdecomp}
 \sum_{\substack{C\in\mathcal {K}_\omega(G)\\ e\subseteq C}}w_C=1
 \qquad  \text{for every } ~ e\in E(G).
\end{equation}

\begin{proposition}\label{prop:cpdual_optimum}
The conic dual of \eqref{eq:CPdual} has the same optimal value, and
\[
 \alpha_0^{\C}(G)=\min\{\alpha\in[0,1]:A_{\alpha}(G)\in{\CP}_n\}.
\]
\end{proposition}
\begin{proof}
Consider the copositive formulation of Coutinho and Oliveira~\cite[(15)]{CO}
\[
\alpha_0^{\C}(G)=\max\{\ip{-A(G)}{X}:X\in {\COP}_n,\ \ip{L(G)}{X}\le1\}.
\]
Recall that the completely positive and copositive cones are closed
convex cones satisfying
$\mathcal{COP}_n^*=\mathcal{CP}_n$(see~\cite{BSM}).
For the scalar constraint $\langle L(G),X\rangle\le1$, introduce a
multiplier $\alpha\ge0$. The Lagrangian is
\[
 \mathcal{L}(X,\alpha)=
 \langle -A(G),X\rangle
 +\alpha\bigl(1-\langle L(G),X\rangle\bigr) =
 \alpha+\langle -A(G)-\alpha L(G),X\rangle.
\]
The conic dual is $ \inf\{\alpha\ge0:A(G)+\alpha L(G)\in\mathcal{CP}_n\}$.
Since completely positive matrices are entrywise nonnegative,
feasibility implies $\alpha\le1$: for every edge $uv$,
$(A(G)+\alpha L(G))_{uv}=1-\alpha$.
Moreover,
\[
 A_{1/2}(G)
 =\frac12(D(G)+A(G))
 =\frac12\sum_{uv\in E(G)}
 (\ve{e}_u+\ve{e}_v)(\ve{e}_u+\ve{e}_v)^T
 \in\mathcal{CP}_n.
\]
Thus, the set of dual feasible parameters is a closed nonempty subset 
of $[0,1]$. Its minimum is attained; denote it by 
$ p^*=\min\{\alpha\in[0,1]:A_\alpha(G)\in\mathcal{CP}_n\}\le\frac12 $.

We next prove the equality of the two optimal values.
If $X$ is copositive feasible and $A_\alpha(G)\in\mathcal{CP}_n$, then
$ 0\le\langle A_\alpha(G),X\rangle $, so 
$ \langle -A(G),X\rangle\le\alpha\langle L(G),X\rangle\le\alpha $.
Hence, weak duality gives $\alpha_0^{\C}(G)\le p^*$.
If $p^*=0$, the reverse inequality follows by taking $X=0$.
Suppose that $p^*>0$, and fix $0\le\beta<p^*$.
Then $A_\beta(G)\notin\mathcal{CP}_n$.
By separation from a closed convex cone~\cite{Rockafellar},
there exists $X\in\mathcal{COP}_n$ such that
$\langle A_\beta(G),X\rangle<0$.
Let $\ell=\langle L(G),X\rangle$.
Since $A_{1/2}(G)\in\mathcal{CP}_n$,
\[
 0\le\langle A_{1/2}(G),X\rangle
 =
 \langle A_\beta(G),X\rangle
 +\left(\frac12-\beta\right)\ell.
\]
Since \(\beta<p^*\leq1/2\) and \(\langle A_\beta(G),X\rangle<0\), the displayed inequality implies \(\ell>0\).
Therefore, $Y=X/\ell$ satisfies
\[
 Y\in\mathcal{COP}_n,\qquad
 \langle L(G),Y\rangle=1,\qquad
 \langle -A(G),Y\rangle>\beta.
\]
Choose $0\le \beta_k<p^*$ with $\beta_k\rightarrow p^*$, and let $Y_k$ be the matrix constructed above for $\beta=\beta_k$.
By weak duality,
\[
\langle L(G),Y_k\rangle=1,\qquad
\beta_k<\langle -A(G),Y_k\rangle\le p^*.
\]
Thus $\langle -A(G),Y_k\rangle\to p^*$. 

To show that the maximum is attained, we construct a bounded sequence with the same objective values. We may omit isolated vertices, since taking the corresponding principal submatrix and extending it back by zeros preserve copositivity and both inner products.

Let $Y_k=(y_{uv})$ for a fixed $k$. Copositivity gives $y_{vv}\ge0$, and $D(G)=L(G)+A(G)$ gives
\[
\sum_{v\in V(G)}d_vy_{vv}
=1-\langle -A(G),Y_k\rangle\le1.
\]
Since $d_v\ge1$, we have $y_{vv}\le1$ for every $v$. For $u\ne v$, applying copositivity to $\ve{e}_u+\ve{e}_v$ gives
\[
y_{uv}\ge-\tfrac12(y_{uu}+y_{vv})\ge-1.
\]
Moreover, the sum of the entries over all edges is $-\langle -A(G),Y_k\rangle/2\le0$. For any fixed edge, the other $m-1$ entries are each at least $-1$, so the entry on that edge is at most $m-1$.

It remains to bound the entries on nonedges. Whenever such an entry exceeds $1$, replace it and its symmetric entry by $1$, one pair at a time. To verify that a replacement preserves copositivity, let $M$ and $M'$ denote the matrices before and after replacing the entries at $uv$ and $vu$. For any $\ve{x}\ge0$, set $s=\ve{x}_u+\ve{x}_v$.
Keep all other coordinates fixed and write $\ve{x}_u=t$, $\ve{x}_v=s-t$,
where $0\le t\le s$. The quadratic form of $M'$ then has the form
\[
f(t)=M_{uu}t^2+2t(s-t)+M_{vv}(s-t)^2+at+b
\]
for some constants $a,b$.
The coefficient of $t^2$ is $M_{uu}+M_{vv}-2\le0$.
Thus, $f$ achieves its minimum on $[0,s]$ at one of the endpoints,
so it suffices to check that $f(0)\ge0$ and $f(s)\ge0$. 
At $t=0$ we have $\ve{x}_u=0$, and at $t=s$ we have $\ve{x}_v=0$. In either case, $\ve{x}_u \ve{x}_v=0$, so changing $M_{uv}$ and $M_{vu}$ does not affect the value of the quadratic form. Since $M$ is copositive, it follows that $f(0)\ge0$ and $f(s)\ge0$.
This shows that $M'$ is copositive.

After all replacements, the resulting matrix $\widehat Y_k$ is copositive and its entries on nonedges lie in $[-1,1]$. 
For each modified pair $u,v$, we have $A(G)_{uv}=L(G)_{uv}=0$ because $u$ and $v$ are nonadjacent. Thus the replacements preserve both the objective value
$\langle -A(G),Y_k\rangle$ and the constraint value $\langle L(G),Y_k\rangle$.
The bounds above are independent of $k$, so $(\widehat Y_k)$ has a convergent subsequence with limit $Y^*$. The copositive cone is closed, and continuity gives
\[
Y^*\in\ {\COP}_n,\qquad
\langle L(G),Y^*\rangle=1,\qquad
\langle -A(G),Y^*\rangle=p^*,
\]
where zero rows and columns are restored at any omitted isolated vertices. Thus the copositive maximum is attained and equals the completely positive minimum $p^*$.
\end{proof}

\begin{lemma}[\cite{DJL}]\label{lemma:comparison}
Let \(M\in\mathbb R^{n\times n}\) be symmetric and entrywise nonnegative. Its comparison matrix \(C(M)\) is defined by $C(M)_{ii}=M_{ii}, C(M)_{ij}=-M_{ij}\quad(i\ne j)$.
Then \(C(M)\succeq0\) if and only if there exists a positive diagonal matrix \(Z\) such that \(ZMZ\) is diagonally dominant. If these equivalent conditions hold, then \(M\in\mathcal{CP}_n\).
\end{lemma}

\begin{theorem}\label{thm:bounds}
Let $G$ have at least one edge. 
Then
\[
\alpha_0(G)\le \alpha_0^{\C}(G),\qquad
\frac1{\omega(G)}\le \alpha_0^{\C}(G)\le\frac12.
\]
The equality in the lower and upper bounds for \(\alpha_0^{\C}(G)\) is characterized as follows.
\begin{enumerate}[label=\textup{(\roman*)}]
\item 
$\alpha_0^{\C}(G)=1/\omega(G)$ if and only if $G$ admits a fractional maximum-clique edge decomposition;
\item 
$\alpha_0^{\C}(G)=1/2$ if and only if $G$ has a triangle-free connected component containing an edge.
\end{enumerate}
In particular, if $G$ is connected and has at least one edge, then $\alpha_0^{\C}(G)=1/2$ if and only if $G$ is triangle-free.
\end{theorem}

\begin{proof}
Every completely positive matrix is positive semidefinite, so $\alpha_0(G)\le \alpha_0^{\C}(G)$. The upper bound follows from the completely positive factorization of \(A_{1/2}(G)\) given in the proof of Proposition \ref{prop:cpdual_optimum}.

(i) The lower bound $\alpha_0^{\C}(G)\ge 1/\omega(G)$ was established
by Coutinho and Oliveira~\cite[Theorem~9]{CO}.
Using the completely positive formulation, we give an alternative
proof that allows us to track equality in each step.

Take any $A_{\alpha}\in\CP_n$. By the definition of complete positivity, there are finitely many nonnegative vectors $b_\ell\ge0$ such that
\[
 A_{\alpha}=\sum_{\ell=1}^p \ve{b}_\ell \ve{b}_\ell^T.
\]
Then the support $S_\ell=\supp(\ve{b}_\ell)=\{v:(\ve{b}_\ell)_v>0\}$ of every nonzero $\ve{b}_\ell$ is a clique of $G$.
Indeed, for distinct nonadjacent vertices \(u,v\), $0=\sum_\ell(\ve{b}_\ell)_u(\ve{b}_\ell)_v$. Every term is nonnegative and therefore must be zero. Thus, a nonzero factor cannot be positive at two nonadjacent vertices.
So $|S_\ell|\le\omega(G)$. Applying the Cauchy--Schwarz inequality on this support gives
\[
 (\one^T\ve{b}_\ell)^2
 =\left(\sum_{v\in S_\ell}(\ve{b}_\ell)_v\right)^2
 \le |S_\ell|\sum_{v\in S_\ell}(\ve{b}_\ell)_v^2
 \le \omega\|\ve{b}_\ell\|^2.
\]
Summing over all factors, we obtain
\[
 \begin{aligned}
 \sum_{\ell=1}^p(\one^T\ve{b}_\ell)^2
 &=\one^TA_{\alpha}\one=\alpha\one^TD\one+(1-\alpha)\one^TA\one\\
 &=2m\alpha+2m(1-\alpha)=2m.
 \end{aligned}
\]
On the other hand,
\[
 \sum_{\ell=1}^p\|\ve{b}_\ell\|^2=\tr(A_{\alpha})
 =\alpha\tr D+(1-\alpha)\tr A=2m\alpha.
\]
Substitution yields $2m\le \omega(2m\alpha)$, or $\alpha\ge1/\omega$. Since this holds for every feasible $\alpha$, we have $\alpha_0^{\C}(G)\ge1/\omega$.

Suppose now that $\alpha_0^{\C}(G)=1/\omega$. Then $A_{1/\omega}$ has a completely positive factorization. 
Each difference $\omega\|b_\ell\|^2-(\mathbf1^Tb_\ell)^2$ is nonnegative, and their sum is zero. Hence, every such difference is zero. For each nonzero factor \(b_\ell\), the equality holds in both inequalities. So $|S_\ell|=\omega$ and $b_\ell$ is constant on its support. Combining factors supported on the same maximum clique gives
\[
 A_{1/\omega}=\sum_{C\in\mathcal K_\omega(G)}\gamma_C\one_C\one_C^T,
 \qquad\gamma_C\ge0.
\]
Fix an edge $e=uv\in E$. The entry on the left is $(A_{1/\omega})_{uv}=1-1/\omega=(\omega-1)/\omega$, whereas the entry on the right is the sum of the weights of all maximum cliques containing $e$. Therefore,
\[
\sum_{\substack{C\in\mathcal {K}_\omega(G)\\ e\subseteq C}}
\gamma_C=\frac{\omega-1}{\omega}.
\]
Since a graph containing an edge has $\omega\ge2$, set
\[
 w_C=\frac{\omega}{\omega-1}\gamma_C\ge0.
\]
For every edge $e$, this gives
\[
 \sum_{\substack{C\in\mathcal {K}_\omega(G)\\ e\subseteq C}}w_C=\frac{\omega}{\omega-1}
 \sum_{\substack{C\in\mathcal {K}_\omega(G)\\ e\subseteq C}}\gamma_C
 =1,
\]
which is a fractional maximum-clique edge decomposition.

Conversely, suppose that \eqref{eq:fracdecomp} holds. Summing the constraints over the edges incident with a vertex $v$ gives
\[
 d_v=(\omega-1)\sum_{\substack{C\in\mathcal {K}_\omega(G)\\ v\in C}}w_C.
\]
Checking the entries on edges, nonedges, and the diagonal yields
\[
 A_{1/\omega}=\frac{\omega-1}{\omega}
 \sum_{C\in\mathcal K_\omega(G)}w_C\one_C\one_C^T\in\CP_n.
\]
Together with the universal lower bound, this gives $\alpha_0^{\C}(G)=1/\omega$.

(ii)
First suppose that $G$ is connected. If $G$ is triangle-free, then $\omega=2$, so $1/\omega\le \alpha_0^{\C}(G)\le1/2$ gives $\alpha_0^{\C}(G)=1/2$.

If $G$ contains a triangle $T$, let
\[
 P_T(G)=L(G-E(T))+\diag(\one_T).
\]
For every $\ve{x}$,
\[
 \ve{x}^TP_T(G)\ve{x}=\sum_{uv\in E(G)\setminus E(T)}(\ve{x}_u-\ve{x}_v)^2+\sum_{v\in T}\ve{x}_v^2.
\]
If this expression is zero, then $x$ is constant on each connected component of $G-E(T)$ and zero on $T$. A path from any vertex to its first vertex in $T$ uses no edge of $E(T)$. Hence every such component meets $T$, and therefore $\ve{x}=0$. Thus $P_T\succ0$. Let $R_\alpha(G)=A_{\alpha}(G)-(1-\alpha)\one_T\one_T^T$.
The off-diagonal entries of $R_\alpha(G)$ are nonnegative. Set \(B_\alpha=(1-\alpha)P_T-(1-2\alpha)D\). Comparing entries gives \((B_\alpha)_{vv}=(R_\alpha)_{vv}\) and \((B_\alpha)_{uv}=-(R_\alpha)_{uv}\) for \(u\ne v\). Since \(B_{1/2}=P_T/2\succ0\), continuity gives \(B_\alpha\succ0\) for some \(\alpha\in(0, \frac{1}{2})\). 
For this \(\alpha\), the diagonal entries of \(R_\alpha\) are positive. Hence \(R_\alpha\geq0\) and
\[
 C(R_\alpha)=B_\alpha=(1-\alpha)P_T-(1-2\alpha)D \succ0.
\]
Lemma~\ref{lemma:comparison} gives $R_\alpha\in\CP_n$. Consequently,
\[
 A_{\alpha}=(1-\alpha)\one_T\one_T^T+R_\alpha\in\CP_n
\]
and $\alpha_0^{\C}(G)<1/2$.

If \(A_{t_0}(G)\in\CP_n\) and \(t_0<t\le1\), then
\[
A_t(G)=\frac{1-t}{1-t_0}A_{t_0}(G)
      +\frac{t-t_0}{1-t_0}D(G)\in\CP_n,
\]
since \(D(G)\in\CP_n\) and $\CP_n$ is convex. Together with closedness, this shows that the feasible parameter set is \([\alpha_0^{\C}(G),1]\).

We now consider the general case. If $G=\bigcup_jG_j$, then $A_{\alpha}(G)$ is block diagonal with the corresponding blocks. 
A block diagonal matrix is completely positive if and only if each diagonal block is completely positive. Therefore,
\begin{equation}\label{eq:components}
 \alpha_0^{\C}(G)=\max_j\alpha_0^{\C}(G_j).
\end{equation}
The general characterization of equality in the upper bound follows from the connected case.
\end{proof}

\begin{corollary}
Suppose that $G$ has at least one edge and admits a chordal completion $F$ with $\omega(F)=\omega(G)=\omega$. Then the following statements are equivalent:
\begin{enumerate}[label=\textup{(\roman*)}]
\item
$\alpha_0(G)=1/\omega$;
\item
$\alpha_0^{\mathcal C}(G)=1/\omega$;
\item
$G$ has a $K_\omega$-decomposition.
\end{enumerate}
Here a $K_\omega$-decomposition is a partition of $E(G)$ into the edge sets of cliques of order $\omega$.
\end{corollary}

\begin{proof}
Corollary~\ref{cor:ow-uniform} gives the equivalence between the first and third statements. A \(K_\omega\)-decomposition is a fractional maximum-clique edge decomposition, so Theorem~\ref{thm:bounds}(i) gives the second statement. Conversely, under the chordal completion hypothesis, Theorem~\ref{thm:chordal-optimal-weights} makes every such fractional decomposition integral.
Each coefficient is at most one by the constraint for any edge of its clique. Hence the cliques with coefficient one partition \(E(G)\).

\end{proof}

\begin{example}
For a complete multipartite graph $G=K_{n_1,\ldots,n_q}$ with $q\ge3$ and all parts nonempty,
\[
 \alpha_0^{\C}(G)=1/q ~\text{if and only if}~ n_1=\cdots=n_q.
\]
Let \(V_1,\ldots,V_q\) be the parts of $G$, with \(|V_i|=n_i\). Then
$\omega(G)=q$. 
Suppose that \(\alpha_0^{\C}(G)=1/q\). By Theorem~\ref{thm:bounds}(i), there are nonnegative weights \(w_C\) satisfying~\eqref{eq:fracdecomp}. Every maximum clique contains exactly one vertex from each part. Fix \(v\in V_i\). For each \(j\neq i\), summing~\eqref{eq:fracdecomp} over the edges joining \(v\) to \(V_j\) gives $n_j=\sum_{C\ni v}w_C$.
Indeed, each maximum clique containing \(v\) contains exactly one such edge. The right-hand side is independent of \(j\), so all parts other than \(V_i\) have the same size. For any two distinct indices \(j,k\), the assumption \(q\geq3\) allows us to choose \(i\notin\{j,k\}\). Hence \(n_j=n_k\), and all parts have equal size.
 
If every part has size $n_0$, each edge lies in exactly $n_0^{q-2}$ maximum cliques. Assigning weight $n_0^{-(q-2)}$ to each maximum clique gives a decomposition.
When $q=2$, the graph is triangle-free, so \(\alpha_0^{\C}(K_{n_1,n_2})=1/2\).
\end{example}

\begin{remark}
The graph $K_3\cup K_2$ contains a triangle, but \eqref{eq:components} gives $\alpha_0^{\C}(K_3\cup K_2)=1/2$. Thus, the reference to connected components is essential in the condition for equality in the upper bound for general graphs.
\end{remark}

\begin{remark}
Let $R$ be the $4\times4$ rook graph, and let $S_0$ be the Shrikhande graph. Both are $6$-regular and have adjacency spectrum $\{6^{(1)},2^{(6)},(-2)^{(9)}\}$. The row and column $4$-cliques of the rook graph cover every edge exactly once, so $\alpha_0^{\C}(R)=1/4$. 
In the Shrikhande graph, each vertex neighborhood induces a $6$-cycle, so its clique number is $3$. Every edge lies in exactly two triangles; assigning weight $1/2$ to each triangle gives $\alpha_0^{\C}(S_0)=1/3$. 
Both graphs are regular and also have the same Laplacian and signless Laplacian spectra, while their completely positive thresholds differ. Thus, these spectra alone do not determine $\alpha_0^{\C}(G)$.

\end{remark}

\subsection{\texorpdfstring{The parameter $\alpha_0^{\C}(G)$ and fractional triangle packings}{The parameter alpha0c(G) and fractional triangle packings}}\label{sec:packing}

For a connected graph containing a triangle, the proof of Theorem~\ref{thm:bounds}(ii) gives a completely positive decomposition of \(A_\alpha(G)\) for some \(\alpha<1/2\). 
We now use fractional triangle packings to obtain an explicit upper bound.
In this subsection, matrices are indexed by the vertices remaining after isolated vertices have been deleted. In particular, \(D\succ0\).

Let $\mathcal T(G)$ be the set of triangles of $G$. 
A fractional triangle packing is a family of nonnegative weights \((w_T)_{T\in\mathcal T(G)}\) satisfying
\begin{equation}\label{eq:packing}
 \ell_e=\sum_{\substack{T\in\mathcal T(G)\\ e\subseteq T}}
 w_T\le1\qquad(e\in E).
\end{equation}
Let 
\[
s_v=\sum_{\substack{T\in\mathcal T(G)\\ v\in T}}w_T 
\]
and define
\begin{equation}\label{eq:P}
 P(w)=\sum_{uv\in E}(1-\ell_{uv})(\ve{e}_u-\ve{e}_v)(\ve{e}_u-\ve{e}_v)^T+\diag(s_v).
\end{equation}
Set
\begin{equation}\label{eq:beta}
 \begin{gathered}
 \beta(w)=\lambda_{\min}(D^{-1/2}P(w)D^{-1/2}),\qquad
 \bst(G)=\max_{w\text{ satisfying }\eqref{eq:packing}}\beta(w),\\
 \Ut(G)=\frac{1-\bst(G)}{2-\bst(G)}.
 \end{gathered}
\end{equation}
If $G$ has no triangles, then $P(w)=L(G)$.
For background on semidefinite programming, see~\cite{Helmberg}.

\begin{theorem}\label{thm:packing}
For every graph $G$ with at least one edge,
\begin{equation}\label{eq:packingbound}
 \frac1{\omega(G)}\le \alpha_0^{\C}(G)\le\Ut(G)\le\frac12,
 \qquad0\le\bst(G)\le\frac12.
\end{equation}
The maximum $\bst(G)$ is attained and is the optimal value of the semidefinite program
\begin{equation}\label{eq:sdp}
 \begin{aligned}
 \max\quad&\beta\\
 \text{subject to}\quad&P(w)-\beta D\succeq0,\\
 &\sum_{\substack{T\in\mathcal T(G)\\ e\subseteq T}}w_T\le1\qquad(e\in E),\\
 &w_T\ge0\qquad(T\in\mathcal T(G)).
 \end{aligned}
\end{equation}
If $G$ is connected and contains a triangle, then $\bst(G)>0$, and hence $\Ut(G)<1/2$.
\end{theorem}
\begin{proof}
Each triangle containing a vertex $v$ contains two edges incident with $v$. Hence
\begin{equation}\label{eq:load}
 \sum_{v\in e}\ell_e=2s_v,\qquad
 \sum_e\ell_e=3\sum_Tw_T=\sum_vs_v.
\end{equation}
By \eqref{eq:P}, the quadratic form of $P(w)$ is
\[
 \ve{x}^TP(w)\ve{x}=\sum_{uv\in E}(1-\ell_{uv})(\ve{x}_u-\ve{x}_v)^2+\sum_vs_v\ve{x}_v^2\ge0.
\]
Thus $P(w)\succeq0$, and its entries satisfy
\[
 P(w)_{vv}=d_v-s_v,\qquad P(w)_{uv}=-(1-\ell_{uv})\quad(uv\in E).
\]
For any feasible packing $w$, the generalized Rayleigh quotient gives
\[
 \beta(w)=\min_{\ve{x}\ne0}\frac{\ve{x}^TP(w)\ve{x}}{\ve{x}^TD\ve{x}}.
\]
Taking $x=\one$ and using \eqref{eq:load}, we get
\[
 0\le\beta(w)\le\frac{\one^TP(w)\one}{\one^TD\one}
 =\frac{\sum_e\ell_e}{2m}\le\frac12.
\]
Every triangle weight lies in $[0,1]$, so the packing feasible region is nonempty and compact. The smallest eigenvalue is continuous, hence $\bst(G)$ is attained. The bounds above give $1/3\le \Ut(G)\le1/2$.

Fix a packing $w$, and let $\beta=\beta(w)$ and
\[
 \alpha=\frac{1-\beta}{2-\beta},\qquad1-2\alpha=(1-\alpha)\beta.
\]
 Write
\[
 R=A_{\alpha}-(1-\alpha)\sum_Tw_T\one_T\one_T^T.
\]
Its off-diagonal edge entries are $R_{uv}=(1-\alpha)(1-\ell_{uv})\ge0$, and its diagonal entries are $R_{vv}=\alpha d_v-(1-\alpha)s_v$. 

Let \(B=(1-\alpha)P(w)-(1-2\alpha)D\). By the choice of \(\alpha\), we have \(B=(1-\alpha)[P(w)-\beta D]\succeq0\). A comparison of entries gives \(B_{vv}=R_{vv}\) and \(B_{uv}=-R_{uv}\) for \(u\ne v\). Thus \(R\) has nonnegative diagonal entries. Its off-diagonal entries are also nonnegative, so \(R\geq0\) and 
\begin{equation}\label{eq:comparisonpacking}
 C(R)=B=(1-\alpha)P(w)-(1-2\alpha)D=(1-\alpha)[P(w)-\beta D]\succeq0.
\end{equation}
Lemma~\ref{lemma:comparison} now gives $R\in\CP_n$. Consequently $A_{\alpha}\in\CP_n$, and therefore
\[
 \alpha_0^{\C}(G)\le\frac{1-\beta(w)}{2-\beta(w)}.
\]
The function $f(b)=(1-b)/(2-b)$ is strictly decreasing on \([0,1/2]\). Choosing a packing that maximizes $\beta(w)$ proves \eqref{eq:packingbound}. The condition $\beta(w)\ge\beta$ is equivalent to $P(w)-\beta D\succeq0$, giving \eqref{eq:sdp}.

If $G$ is connected and contains a triangle $T$, assign weight $1$ to $T$ and weight $0$ to all other triangles. Then $P(w)=P_T\succ0$, as shown in the proof of Theorem~\ref{thm:bounds}(ii). Since $D\succ0$, we have $\beta(w)>0$, and hence $\bst(G)>0$.
\end{proof}

Entrywise nonnegative scaled diagonally dominant matrices provide an inner approximation of the completely positive cone~\cite{GPS2020}.
The following proposition identifies $U_\triangle(G)$ as the smallest feasible parameter within the class of decompositions used above.

\begin{proposition}\label{prop:inner}
The parameter $\Ut(G)$ equals the smallest $\alpha\in[0,1]$ for which there is a decomposition
\begin{equation}\label{eq:inner}
 \begin{gathered}
 A_{\alpha}=\sum_{T\in\mathcal T(G)}a_T\one_T\one_T^T+R,\qquad a_T\ge0,\\
 R\ge0\quad\text{and }R\text{ is scaled diagonally dominant}.
 \end{gathered}
\end{equation}
Here scaled diagonal dominance means that there is a positive diagonal matrix $Z$ such that $ZRZ$ is diagonally dominant.
\end{proposition}
\begin{proof}
By Lemma~\ref{lemma:comparison}, a symmetric nonnegative matrix \(R\) is scaled diagonally dominant if and only if $C(R)\succeq0$. 

Theorem~\ref{thm:packing} constructs \eqref{eq:inner} at $\alpha=\Ut(G)\le1/2$. Conversely, suppose that \eqref{eq:inner} is feasible for $\alpha<1$, and take $w_T=a_T/(1-\alpha)$. Comparing edge entries gives $\ell_e\le1$, so $w$ is a fractional triangle packing. 
Substituting \(a_T=(1-\alpha)w_T\) and comparing entries as in~\eqref{eq:comparisonpacking}, we obtain \(C(R)=(1-\alpha)P(w)-(1-2\alpha)D\succeq0\).
Since $\alpha<1$, it follows that
\[
P(w)\succeq\frac{1-2\alpha}{1-\alpha}D.
\] 
This inequality gives $\beta(w)(1-\alpha)\geq1-2\alpha$,
and hence $\alpha(2-\beta(w))\geq1-\beta(w)$.
As \(0\leq\beta(w)\leq1/2\), division by \(2-\beta(w)>0\) yields
\[
\alpha\geq\frac{1-\beta(w)}{2-\beta(w)}
\geq U_\triangle(G).
\]
The value $\alpha=1$ does not affect the minimum, since a feasible value at most $1/2$ already exists.
\end{proof}

\begin{remark}
Proposition~\ref{prop:inner} determines the exact optimal value of the stated completely positive inner approximation. It does not imply $\alpha_0^{\C}(G)=\Ut(G)$. Indeed, $\bst(G)\le1/2$ gives $\Ut(G)\ge1/3$, whereas $\alpha_0^{\C}(K_4)=1/4$. 
\end{remark}

\begin{corollary}\label{cor:distance}
Suppose that $G$ is connected and contains a triangle $T$. Define
\[
 \kappa_T=\sum_{v\in V}d_v\bigl(\dist(v,T)+1\bigr),\qquad
 \dist(v,T)=\min_{u\in V(T)}\dist(v,u).
\]
Then
\begin{equation}\label{eq:distance}
 \alpha_0^{\C}(G)\le\Ut(G)<\frac{\kappa_T-1}{2\kappa_T-1}<\frac12.
\end{equation}
\end{corollary}
\begin{proof}
Again take the packing that assigns weight $1$ only to $T$, and denote its positive definite matrix by $P_T$. For any vertex $v$, let $v=v_0,v_1,\ldots,v_s=u\in T$ be a shortest path from $v$ to $T$, where $s=\dist(v,T)$. This path uses no edge of $E(T)$. For every real vector  $\ve{x}\in\mathbb R^{V(G)}$, we have
\[
 \ve{x}_v=\ve{x}_u+\sum_{i=0}^{s-1}(\ve{x}_{v_i}-\ve{x}_{v_{i+1}}).
\]
Applying the Cauchy--Schwarz inequality yields 
\[
 \ve{x}_v^2\le(s+1)\left[\ve{x}_u^2+\sum_{i=0}^{s-1}(\ve{x}_{v_i}-\ve{x}_{v_{i+1}})^2\right]
 \le(s+1)\ve{x}^TP_T\ve{x}.
\]
Since $P_T\succ0$, the Cauchy--Schwarz inequality, with equality at $\ve{x}=P_T^{-1}\ve{e}_v$, gives
\[
 (P_T^{-1})_{vv}=\max_{\ve{x}\ne0}\frac{\ve{x}_v^2}{\ve{x}^TP_T\ve{x}}\le\dist(v,T)+1.
\]
Let $\beta_T=\lambda_{\min}(D^{-1/2}P_TD^{-1/2})$. The matrix $D^{1/2}P_T^{-1}D^{1/2}$ is positive definite and has order at least $3$, so its largest eigenvalue is strictly smaller than its trace. Since \mbox{$1/\beta_T=\lambda_{\max}(D^{1/2}P_T^{-1}D^{1/2})$}, it follows that
\[
 \frac1{\beta_T}<\tr(D^{1/2}P_T^{-1}D^{1/2})
 =\sum_vd_v(P_T^{-1})_{vv}\le\kappa_T.
\]
Therefore $\bst(G)\ge\beta_T>1/\kappa_T$. Applying the strictly decreasing function $f(b)=(1-b)/(2-b)$ proves \eqref{eq:distance}.
\end{proof}

\section*{Declaration on the use of AI}

During the preparation of the manuscript, the authors used ChatGPT-6 for language refinement and technical editing.
Following the use of this tool, the authors reviewed and edited the content and substantially revised the proof for clarity and rigor.
The authors checked the resulting arguments, reviewed and verified all proofs, and take full responsibility for the content of this paper.

\section*{Funding}
The research of Liu and Yuan was supported by the National Natural Science Foundation of China (Nos. 12271337 and 12371347).
\section*{Declaration of interest}
The authors declare no known conflicts of interest.

\end{document}